\input amstex
\documentstyle{amsppt}

\centerline{\bf ON FINITE SECTIONS OF POWER SERIES}

\smallskip

\centerline{\bf AND INFINITE NON-NEGATIVE MATRICES}

\smallskip

\centerline{\bf S.V. Savchenko}

\smallskip

\centerline{L.D. Landau Institute for Theoretical Physics, Russian Academy of Sciences}
\centerline{Kosygin str. 2, Moscow 119334, Russia}

\smallskip

\centerline{{\sl e-mail}:\ savch$\@$itp.ac.ru}

\smallskip

\centerline{\sl Dedicated to Sergey Matveenko on the occasion of his 65th birthday}

\bigskip

{\bf Abstract.} Let $H$ be a one-sided infinite irreducible aperiodic lower
Hessenberg matrix with non-negative entries
(by definition, all its entries above the first superdiagonal are zeros and
all its entries on the first superdiagonal are positive)
and $H_{n}$ be its $n$th truncation
(of order $n$). In the present paper, we assume that the limit $\lambda(H)$
of the spectral radius $\lambda(H_{n})$ of $H_{n}$ is finite
and study relations between asymptotic properties of $H$, i.e. the rate of convergence
of $\lambda(H_{n})$ to $\lambda(H),$  and its ergodic (recurrent)
properties, i.e. the rate of convergence of entries of $H^{p}/\lambda(H)^{p}$ to their limits.
Based on our results on the rate of convergence
of zeros of partial sums to zeros of the sum of the original power series,
we prove that positive recurrence of $H$ (i.e. entrywise convergence
of $H^{p}/\lambda(H)^{p}$ to a positive matrix) implies that $\sum\limits_{n=1}^{\infty} \lambda(H)-\lambda(H_{n}) <\infty.$
In turn, strong positive recurrence of $H$ (i.e. exponentially fast convergence
of entries of $H^{p}/\lambda(H)^{p}$
to their (positive) limits) means that $\lambda(H_{n})$ also converges to $\lambda(H)$
at geometric rate. Generally speaking,
the converse does not hold even if $H$ is a tridiagonal matrix (i.e. only the first subdiagonal,
the main diagonal, and the first superdiagonal can have positive entries). However, it will be true when $H$ is the transpose of a Leslie matrix
(i.e. only the first superdiagonal and column can have positive entries). With the use of Jentzsch-Szego's theorem
and Rouche's theorem we show that a Leslie matrix is strongly positive recurrent
if and only if the Perron eigenvalue of its $n$th truncation is uniformly separated
from the rest part of the spectrum. It is conjectured that this also holds in the general case.

\bigskip


\smallskip


\bigskip

\centerline{\bf \S 1. Introduction }

\smallskip

For an arbitrary infinite matrix $M$ all of whose entries are non-negative,
let $\lambda_{n}(M)$ be the supremum
of the spectral radii (Perron roots) of its principal submatrices of order $n.$
The limit $\lambda(M)$ of $\lambda_{n}(M)$ (as $n\to\infty$)
is called {\sl the intrinsic spectral radius} of $M.$
Note that $\lambda(M)$ can also be defined
as the supremum of the spectral radii (Perron roots)
of all finite principal submatrices of $M.$
In the sequel, mainly, for simplicity,
we assume that the original non-negative
matrix $M$ is irreducible and aperiodic.
(In fact, irreducibility and aperiodicity are restrictions on the placement of
positive entries of $M.$ The corresponding definitions will be given below in Section 2 in purely graph-theoretic terms.)
Moreover, we will always assume that $\lambda(M)<\infty.$

In the irreducible case, by solidarity theorem [24],
the entries of the power series $\sum\limits_{p=0}^{\infty}M^{p}z^{p}$
have common radius of convergence $R(M),$ which is called
the {\sl parameter of convergence } and by
the Seneta-Sarymsakov theorem (see [17], [20], [21]), is equal to $\lambda(M)^{-1}.$
So, $\lambda(M)$ is equal to the upper limit of the $p$th root of
any given entry of $M^{p}$ (i.e. the $p$th power of $M$).
By the Cauchy-Hadamard theorem, the power series
$\sum\limits_{p=0}^{\infty}M^{p}z^{p}$ (entrywise) converges for each $z$ with $|z|<1/\lambda(M)$
(and according to [24], exhibits many properties of the resolvent operator
within this disc).
If the series $\sum\limits_{p=0}^{\infty}M^{p}\lambda(M)^{-p}$ is also (entrywise) convergent,
then $M$ is called {\sl transient}.
Otherwise, it is {\sl recurrent}.

Obviously, if $M$ is transient, then all entries of $M^{p}\lambda(M)^{-p}$
are convergent to zero.
In fact, in the aperiodic case, $M^{p}\lambda(M)^{-p}$ always
(entrywise) converges (see [24]). The limit is either the zero matrix or a rank one matrix with positive entries.
In the last case, $M$ is called {\sl positive recurrent}. If entries of $M^{p}\lambda(M)^{-p}$
converge to their positive limits at a geometric rate (exponentially fast) as $p\to \infty,$
then $M$ is {\sl strongly positive recurrent}. In particular, any finite non-negative
irreducible matrix belongs to this class.

By the Perron-Frobenius theorem, if an irreducible $M$ is finite, then
there exists a positive eigenvector associated with the (Perron) eigenvalue $\lambda(M).$
In the infinite case, we can only guarantee that there exists a positive vector $\vec{\xi}$ such that
$M\vec{\xi}\le \lambda(M)\vec{\xi}.$
(This notation means that each entry of $M\vec{\xi}$ is not greater than
the corresponding entry of $\lambda(M)\vec{\xi}.$)
In fact, $\lambda(M)$ can be defined as the minimum of
$\lambda$ for which one can find a positive $\vec{\xi}$ such that $M\vec{\xi}\le \lambda\vec{\xi}.$
If $M$ is recurrent, then there exists an unique (up to multiplication
by positive constants) pair of positive eigenvectors  $\vec{\xi}$ and $\vec{\eta}$ associated with
the eigenvalue $\lambda(M)$ of $M$ and $M^{\top},$ respectively. Their scalar
product $\vec{\eta}^{\top}\vec{\xi}$ will be finite if and only if $M$ is positive recurrent.
In this case,
$M^{p}\lambda(M)^{-p}$ converges to $\vec{\xi}\vec{\eta}^{\top},$
where positive eigenvectors $\vec{\xi}$ and $\vec{\eta}$ are taken so that
$\vec{\eta}^{\top}\vec{\xi}=1.$

The present paper is devoted to
the old problem of finding relations between
asymptotic spectral properties of $M,$
i.e. the rate of convergence of $\lambda_{n}(M)$ to $\lambda(M),$
and its ergodic (recurrent) properties,
i.e. the rate of convergence of entries of $M^{p}/\lambda(M)^{p}$ to their limits.
Proofs of its main theorems
are based on the method of (closed walk) generating functions
and our results on the rate of convergence of positive zeros
of partial sums to the positive zero of the sum
of the original power series with non-negative coefficients
and negative constant term.
Definitions of closed walk generating functions (they are used in many
branches of mathematics and physics; see, for instance, [12] and [11], respectively)
and elements of the so-called $R$-theory (see [24]) are given in Section 2.
In turn, the results on convergence are presented in Sections 3 and 4 of the paper.
General facts on convergence of zeros of partial sums to
zeros of the sum of the original power series are given in Appendix A.1.
It is possible that they are well known to experts, but unfortunately,
we did not find them clearly formulated in the literature (even in [3] and [4]).
By this reason, we present them in our paper.

It can be shown that even infinite non-negative matrices which are very close
to finite ones in their recurrent properties (in particular, closed walk generating
functions associated with them are also rational functions) can demonstrate bad
asymptotic spectral properties (i.e. the rate of convergence of $\lambda_{n}(M)$ to $\lambda(M)$
is slow enough). However, as we will see, it is not so in the case of
an infinite non-negative lower-Hessenberg matrix $H.$
By definition, all its entries above the first superdiagonal are zeros.
In Section 5, we show that if $H$
is positive recurrent, then the difference
$\lambda(H)-\lambda_{n}(H)$ is summable
(i.e. $\sum\limits_{n=1}^{\infty}\bigl(\lambda(H)-\lambda_{n}(H)\bigr)<\infty$).
Moreover, if $H$
is strongly positive recurrent, then this
difference converges to $0$ at a geometric rate.

Is the converse true, either? It turns out that an answer to this question
depends on the placement of positive entries lying below the main diagonal. If they all are placed in
the first column (i.e. $H$ is the transpose of a Leslie matrix), then it is affirmative.
However, it will be negative when all the positive entries are placed on
the first subdiagonal.  Such a matrix is called {\sl tridiagonal} and is usually denoted by $T.$
In Section 6, we show that
generally, exponentially fast convergence of $\lambda(T)-\lambda_{n}(T)$ to $0$ does not
even mean that $T$ is recurrent.

So, the following general question naturally appears:
How can one characterize strong positive recurrence of $M$ in terms of the spectral
properties of its $n$th section $M_{n}$? We conjecture that aperiodic $M$ is strongly positive
recurrent if and only if there exists a positive constant $\delta>0$ not depending on $n$
such that for each $n\ge 1,$ the non-Perron spectrum $Spec(M_{n})\setminus \lambda(M_{n})$ of $M_{n}$
lies inside the circle of radius $\lambda(M)-\delta.$ It was proved almost
thirty years ago in [18] that this condition is necessary for strong positive recurrence.
In Section 7, based on the Jentzsch-Szego theorem (see [10] and [23]), we show that it is also
sufficient in the case where $M$ is a Leslie matrix.
Finally, in Section 8, we generalize the above results on $H$ to the case of
an almost triangular non-negative matrix (all of its entries above some
superdiagonal or below some subdiagonal are zeros) and the adjacency matrix
of an infinite graph obtained from a finite connected graph by attaching
one-sided infinite paths (rays) to its vertices.

\bigskip

\centerline{\bf \S 2. Closed walk generating functions}

\smallskip

For a given index $v$ of $M,$
the $(v,v)$th entry of $M^{p}$ is the sum of products of the form
$$M(v_{1},v_{2})M(v_{2},v_{3})...M(v_{p-1},v_{p})M(v_{p},v_{p+1}),$$
where $v_{1}=v_{p+1}=v.$ If $M(v_{k},v_{k+1})=0$ for some $k=1,...,p,$ then
the whole product is also equal to zero. So, it makes sense in introducing
the digraph ${\Cal D}$ of $M$: its vertex-set $V({\Cal D})$ coincides with
the index-set $I(M)$ of $M$ and $(u,w)$ is an arc of it iff $M(u,w)\neq 0.$
Note that now any sequence $v_{1},v_{2},...,v_{p},v_{p+1},$ where $v_{p+1}=v_{1}$
and $M(v_{i},v_{i+1})\neq 0$ for each $i=1,...,p,$ can be considered as a
{\sl closed walk} of length $p$ on $\Cal{D}.$

By definition, a digraph is {\sl strongly connected} if for any two distinct vertices of it,
there is a closed walk containing them.
The matrix $M$ will be {\sl irreducible} if its digraph ${\Cal D}$ is strongly connected.
In turn, $M$ will be {\sl aperiodic} if the greatest common divisor (GCD) of the lengths
of closed walks on $\Cal{D}$ is equal to one.

Let $G(M,z)$ be the diagonal entry of the power series $\sum\limits_{p=0}^{\infty}M^{p}z^{p}$
corresponding to $v$
(so, $G(M,z):=\sum\limits_{p=0}^{\infty}M^{p}(v,v)z^{p}$)
and
$\Cal{CW}({\Cal D},v)$ be the set of all closed walks $\gamma$
starting (and ending) at $v$ in the digraph ${\Cal D}$ of $M.$
Denote by
$M(\gamma)$ the product of the entries of $M$ along $\gamma$ and by
$\ell(\gamma)$ the length of $\gamma.$
One can see that $M^{p}(v,v)$ is the sum of $M(\gamma)$
taken along all closed walks $\gamma$ of length $p$
starting (and ending) at $v$ in the digraph ${\Cal D}.$
So,
$$G(M,z)=\sum\limits_{\gamma\in \Cal{CW}({\Cal D},v)}
M(\gamma)z^{\ell(\gamma)}.$$
By this reason, $G(M,z)$ is often called a closed walk generating function.
In probability theory, it is also called the return generating function
(associated with the index $v$ of $M$).
We can also define the first return generating function
$$f(M,z):=\sum\limits_{\gamma\in \Cal{SCW}({\Cal D},v)}M(\gamma)z^{\ell(\gamma)},$$
where
$\Cal{SCW}({\Cal D},v)$ is the set of all (simple) closed walks $\gamma$
starting (and ending) at $v$ in the digraph ${\Cal D}$ of $M$ and not containing
$v$ as an intermediate vertex.
By Feller's identity,
$$G(M,z)=\frac{1}{1-f(M,z)}.$$
This identity is a direct consequence of the fact that
$\Cal{CW}({\Cal D},v)$ is a semigroup with respect to the operation of concatenation,
$\Cal{SCW}({\Cal D},v)$ is the generating set of $\Cal{CW}({\Cal D},v),$
and any member of $\Cal{CW}({\Cal D},v)$ can be represented uniquely as
(possibly, iterated) concatenation of members of $\Cal{SCW}({\Cal D},v)$
(note that in contrast with the fundamental theorem of arithmetic, the order of
factors is important, here).

Let $R(M)$ and $r(M)$ be the radii of convergence of $G(M,z)$
and $f(M,z),$ respectively. In the general case, we have
$R(M)\ge 1/\lambda(M).$
However, for the irreducible case, $R(M)$ does not depend on $v$ and equals $1/\lambda(M),$
while $r(M)$ can depend on $v$ (for simplicity, we do not reflect this in the notation).
Obviously, $R(M)\le r(M).$ Feller's identity and Pringsheim's theorem imply that
$R(M)=r(M)$ if $f(M,r(M))\le 1.$ Otherwise, $R(M)$ is the unique positive root of $f(M,z)=1$.

One can see that $M$ is recurrent iff $f(M,r(M))\ge 1.$
In other words, $M$ is transient iff $f(M,r(M))<1.$
In the recurrent case, $f(M,R(M))=1.$
By the renewal theorem (see [5]),
$M$ is positive recurrent iff $f(M,R(M))=1$  and $f^{\prime}(M,R(M))<\infty$
(if $f(M,z)=\sum\limits_{p=1}^{\infty}f_{p}z^{p},$ then
$f^{\prime}(M,z)=\sum\limits_{p=1}^{\infty}pf_{p}z^{p-1}$).
Finally, $M$ is strongly positive recurrent iff $f(M,r(M))>1$
or, the same, $r(M)>R(M).$ In this case,
$G(M,z)$ admits a meromorphic extension in $|z|<r(M)$ with a simple pole at $z=R(M).$

We say that $\{M_{n}\}_{n=1}^{\infty}$ is an exhaustive sequence of finite
principal submatrices of $M$ if $I(M_{n})\subset I(M_{n+1})$ and
$\bigcup\limits_{n=1}^{\infty}I(M_{n})=I(M).$ (Note that here, we
implicitly assume that $I(M_{1})$ contains the given vertex $v.$)
In the case where $I(M)=\Bbb{N},$ we always assume that $I(M_{n})=\{1,...,n\}.$
In particular, if $M$ is a one-sided infinite matrix, then $M_{n}$ is the $n$th truncation
($n$th section) of $M.$ (So, $M_{n}$ is a principal submatrix of order $n$ of $M$.)

Let $g(z)=\sum\limits_{p=1}^{\infty}g_{p}z^{p}$ and
$f(z)=\sum\limits_{p=1}^{\infty}f_{p}z^{p}$ be two power series
with non-negative coefficients and zero constant term. We say that $g(z)$ is a subseries of
$f(z)$ if $g_{p}\le f_{p}$ for each $p\ge 1.$ In particular,
if $g_{p}=f_{p}$ for each $p=1,...,n$ and $g_{p}=0$ for any $p\ge n+1,$
then $g(z)$ is the $n$th partial sum ($n$th section) of $f(z)$
which is usually denoted by $f_{n}(z).$
(So, $f_{n}(z)$ is a polynomial of degree at most $n.$)

Let $f_{n}(M,z)$ and $M_{n}$ be the $n$th  sections of $f(M,z)$ and $M,$ respectively.
(Note that $M_{n}$ need not be irreducible.)
Obviously, $f(M_{n},z)$ is always a subseries of $f(M,z).$ If $f_{n}(M,z)$ is a subseries
of $f(M_{n},z)$
(i.e. the coefficients of the first $n$ terms of $f(M,z)$ and
$f(M_{n},z)$ coincide with each other),
then
$$f_{n}(M,z)\le f(M_{n},z) \le f(M,z).$$
Recall that $R(M_{n})$
is the unique positive root of $f(M_{n},z)=1.$
Let $R_{n}(M)$ be
the unique positive root of $f_{n}(M,z)=1.$
The above inequality implies that
$$R(M)\le R(M_{n})\le R_{n}(M).$$
As
$$\lambda(M)-\lambda_{n}(M)\le
\lambda(M)-\lambda(M_{n})\le \frac{R(M_{n})-R(M)}{R(M)R(M_{n})}\le
\frac{R_{n}(M)-R(M)}{R(M)^{2}},\eqno(1)$$
in the considered case, possible results on the rate of convergence
of $R_{n}(M)$ to $R(M)$ give us useful information on the rate of convergence
of $\lambda(M_{n})$ to $\lambda(M).$
The reader can find them in the next two sections.

\bigskip

\centerline{\bf \S 3. Partial sums of power series with non-negative coefficients.}

\smallskip

\centerline{\bf General results and their consequences}

\smallskip

Let $f(z)=\sum\limits_{k=1}^{\infty}f_{k}z^{k}$ be
a power series with non-negative coefficients
(as usual, we assume that there are infinitely many
positive numbers among them) and zero constant term,
$f_{n}(z)=\sum\limits_{k=1}^{n}f_{k}z^{k}$
be its $n$th partial sum (section), and $r$ be its radius of convergence.
For a given $A\in (0,\infty),$
let $a_{n}$ be the unique positive root of $f_{n}(z)=A.$
Then $\{a_{n}\}_{n=1}^{\infty}$ is a sequence of non-increasing positive numbers.
This means that $a_{n}$ converges to some $a\ge 0$ and $f(a)\le A.$
Denote by $\theta_{n}$ the difference $a_{n}-a.$
How fast does $\theta_{n}$ converge to $0$?
As the case of arbitrary $a$ and $A$ can be reduced to the case of $a=A=1$
by considering the coefficients $f_{k}a^{k}/A$ instead of $f_{k},$
the following (simple, but important) proposition will help us to clear
the situation.

\smallskip

{\bf Lemma 1}.
{\sl Let $\theta_{n}$ be the non-negative root of
$\sum\limits_{k=1}^{n}f_{k}\bigl(1+\theta\bigr)^{k}=1,$
where $f_{1},...,f_{n}$ are non-negative numbers
whose sum is not greater than $1$ (of course, we assume that at least one of them
is positive) and}
$$R_{n}:=\frac{1-\sum\limits_{k=1}^{n}f_{k}}{\sum\limits_{k=1}^{n}kf_{k}}.$$
{\sl Then }
$$e^{-nR_{n}}R_{n}\le \theta_{n}\le R_{n}.\eqno(2)$$

{\bf Proof:} Let $f_{n}(x)=\sum\limits_{k=1}^{n}f_{k}x^{k}$ and $b>a>0.$
As $f_{n}(b)-f_{n}(a)=\int\limits_{a}^{b}f^{\prime}_{n}(x)dx$ and
$f^{\prime}_{n}(x)=\sum\limits_{k=1}^{n}kf_{k}x^{k-1}$
also admits only non-negative coefficients and hence, is a non-decreasing function
on $[a,b],$ we have
\footnote[1]{The inequality presented below
is also a direct consequence of the mean value inequality
(or Lagrange's mean value theorem). Note that for each
$n\ge 1,$ the differentable function $f_{n}(x)$ is convex on $(0,\infty)$
(because $f_{n}^{\prime\prime}(x)\ge 0$ for $x\in (0,\infty)$)
and
hence, $f_{n}(y)\ge f_{n}(x)+f^{\prime}_{n}(x)(y-x)$ for any two $x,y\in (0,\infty)$.
This implies $(3)$ at once.}
$$f^{\prime}_{n}(a)=\min\limits_{a\le x\le b} f^{\prime}_{n}(x)\le
\frac{f_{n}(b)-f_{n}(a)}{b-a}\le
\max\limits_{a\le x\le b}
f^{\prime}_{n}(x)=f^{\prime}_{n}(b).\eqno(3)$$
Take $a=1$ and $b=1+\theta_{n}.$
Then $f_{n}(a)=\sum\limits_{k=1}^{n}f_{k}$ and $f_{n}(b)=1.$
Since $f^{\prime}_{n}(a)=f^{\prime}_{n}(1)=\sum\limits_{k=1}^{n}kf_{k},$ the LHS of $(3)$
means that $\theta_{n}\le R_{n}.$
\footnote[2]{This upper bound can also be obtained with the use of
Newton's binomial formula only because
$1=\sum\limits_{k=1}^{n}f_{k}\bigl(1+\theta_{n}\bigr)^{k}\ge
\sum\limits_{k=1}^{n}f_{k}+\sum\limits_{k=1}^{n}kf_{k}\theta_{n}.$}
In turn,
$$f^{\prime}_{n}(b)=
\sum_{k=1}^{n}kf_{k}\bigl(1+\theta_{n}\bigr)^{k-1}\le
\bigl(1+\theta_{n}\bigr)^{n}\sum_{k=1}^{n}kf_{k}\le
e^{n\theta_{n}}\sum_{k=1}^{n}kf_{k}.$$
So, the RHS of $(3)$ implies that $e^{-n\theta_{n}}R_{n}\le
\theta_{n}.$
As $\theta_{n}\le R_{n},$ we also have $e^{-nR_{n}}R_{n}\le \theta_{n}.$
The lemma is proved.

\smallskip

The following proposition is a simple consequence of Lemma 1.
To formulate it, we need some additional notions and notation.
Let $a_{n}$ and $b_{n}$ be two sequences of positive numbers.
We write $a_{n}\asymp b_{n}$ or $a_{n}\sim b_{n}$
if $ca_{n}\le b_{n} \le Ca_{n}$ for some $c,C>0$ and each $n\ge 1$
or $\lim\limits_{n\to \infty}a_{n}/b_{n}=1,$ respectively.

\smallskip

{\bf Theorem 1}. {\sl
Assume that $f_{1},...,f_{n},...$ is a sequence of non-negative numbers
with infinitely many positive terms
whose sum is not greater than $1$ and $\theta_{n}$ is defined for each $n$
as above. If
$nR_{n}\to 0$ or $nR_{n}=O(1)$ (i.e. $nR_{n}\le C$ for some $C>0$)
or $nR_{n}\to \infty,$ then $\theta_{n}\sim R_{n}$ or
$\theta_{n}\asymp R_{n}$ or $n\theta_{n}\to \infty,$ respectively.}

\smallskip

{\bf Proof:}
The first two statements are direct consequences of $(2).$
Multiplying the inequality $R_{n}\le \theta_{n}e^{n\theta_{n}}$
obtained in the proof of Lemma 1 by $n$ yields
$nR_{n}\le n\theta_{n}e^{n\theta_{n}}.$ So, if for some subsequence of $n,$
$n\theta_{n}$ is bounded away from above, then the same will hold
for $nR_{n}.$ This proves the third proposition. The theorem is proved.

\smallskip

Let us set $f:=\sum\limits_{k=1}^{\infty}f_{k}$ and
consider first the case $f<1$ in detail. Obviously, if
$r>1,$ then the limit of $\theta_{n}$ as $n\to\infty$ is positive.
However, $\theta_{n}$ must tend to $0$ when $r=1.$
Assume $f^{\prime}:=\sum\limits_{k=1}^{\infty}kf_{k}<\infty.$
Then the limit of $R_{n}$ is equal to $(1-f)/f^{\prime}>0.$
In particular, this means that $nR_{n}$ tends to infinity as $n\to \infty.$
By Theorem 1, $n\theta_{n}$ must also tend to infinity. The following proposition
shows that the same holds in the remaining case $f^{\prime}=\infty.$

\smallskip

{\bf Proposition 1}. {\sl Assume that $f<1.$ Then}
$$\lim\limits_{n\to\infty}n\theta_{n}=\infty.$$

{\bf Proof:}
By Theorem 1, we need to prove that
$\lim\limits_{n\to\infty}nR_{n}=\infty.$
So, as
$$\frac{1-f}{\sum\limits_{k=1}^{n}kf_{k}}\le R_{n},$$
it suffices to show that $\sum\limits_{k=1}^{n}kf_{k}=o(n).$
Since $f=\sum\limits_{k=1}^{\infty}f_{k}<\infty,$
for any $\epsilon>0,$
we can choose $m=m(\epsilon)$ such that $\sum\limits_{k=m+1}^{\infty}f_{k}<\epsilon.$
Let $N=N(\epsilon)>m$ be any positive integer such that $m/N<\epsilon.$ Then for
each $n\ge N,$ we have
$$\sum\limits_{k=1}^{n}\frac{k}{n}f_{k}=
\sum\limits_{k=1}^{m}\frac{k}{n}f_{k}+\sum\limits_{k=m+1}^{n}\frac{k}{n}f_{k}\le
\frac{m}{n}\sum\limits_{k=1}^{m}f_{k}+\sum\limits_{k=m+1}^{\infty}f_{k}\le
\epsilon f+\epsilon=\epsilon(f+1).$$
The proposition is proved.

\smallskip

The quantity $n\theta_{n}$
can tend to infinity even if $f=1$ (and $f^{\prime}=\infty$).
Indeed, if $f_{k}=a_{\delta}^{-1}k^{-1}\ln^{-1-\delta}(k+1),$ where $\delta>0$ and
$a_{\delta}=\sum\limits_{k=1}^{\infty}k^{-1}\ln^{-1-\delta}(k+1)$
(i.e. $a_{\delta}$ is the normalizing multiplier), then
by Euler's rule for estimation of the sum of a series by integrals,
we have
$$R_{n}=\frac{\sum\limits_{k=n+1}^{\infty}f_{k}}{\sum\limits_{k=1}^{n}kf_{k}}
\sim
\frac{\int\limits_{n}^{\infty}x^{-1}\ln^{-1-\delta}x dx}{\int\limits_{2}^{n}\ln^{-1-\delta}x dx}
\sim
\frac{\ln^{-\delta} n}{\delta}\biggl/\frac{n}{\ln^{1+\delta}n}
\sim
\frac{\ln n}{\delta n}.$$
As $nR_{n}\to \infty,$ then by Theorem 1,
$n\theta_{n}\to \infty.$

The fact that for each $x\in (0,1),$ the inequality
$$x-\frac{x^{2}}{2}\le \ln(1+x) \le x$$
holds implies that if $x_{n}=(1+\alpha) \frac{\ln n}{n},$ then
$$(1+\alpha) \ln n - \frac{(1+\alpha)^{2}}{2} \frac{\ln^{2} n}{n} \le
n\ln(1+x_{n})\le (1+\alpha)\ln n.$$
In particular, for $\alpha > 0$ and sufficiently large $n,$
we have
$$a_{\delta}^{-1}n^{-1}\ln^{-1-\delta}(n+1)
(1+x_{n})^{n}> (2a_{\delta})^{-1} n^{\alpha} \ln^{-1-\delta}(n+1)>1.$$
Thus, for each $\alpha >0$ and sufficiently large $n,$
$$\theta_{n}\le (1+\alpha)\frac{\ln n}{n}.$$
In particular, this means that
$\theta_{n}$ cannot be asymptotically equal to $R_{n}$ when $\delta <1.$

\smallskip

As we have seen above, even the condition
$\lim\limits_{n\to\infty}n\theta_{n}=\infty$
does not generally mean that $f<1.$
However,
the following proposition implies that
if for some $\gamma\in (0,1),$ the quantity $n^{\gamma}\theta_{n}$
is bounded away from zero, then $f<1.$

\smallskip

{\bf Proposition 2}. {\sl If $f=1,$ then}
$$\liminf\limits_{n\to\infty}\frac{n\theta_{n}}{\ln n}\le 2.$$

{\bf Proof:}
If $f=1$ and $\sum\limits_{k=1}^{\infty}kf_{k}<\infty,$ then
the proof of Theorem 2 presented below implies that $\theta_{n}=o(n^{-1})$ and hence,
the limit is equal to $0.$

Assume now that
$\sum\limits_{k=1}^{\infty}kf_{k}=\infty.$ Then for each $\epsilon>0,$
there exist infinitely many $k_{p}$ such that $f_{k_{p}}> k_{p}^{-2-\epsilon}$
(in the opposite case, the series $\sum\limits_{k=1}^{\infty}kf_{k}$ would converge).
For each $\epsilon^{\prime} > \epsilon$ and each sufficiently large $p,$
we have
$$f_{k_{p}}\Bigl(1+(2+\epsilon^{\prime})\frac{\ln k_{p}}{k_{p}}\Bigr)^{k_{p}}>1.$$
This means that for each $\epsilon^{\prime} > 0,$
there always exists an infinite sequence $\{k_{p}\}_{p=h}^{\infty}$ such that
$\theta_{k_{p}}< (2+\epsilon^{\prime})\frac{\ln k_{p}}{k_{p}}$ and hence,
the limit is not greater than $2.$ The proposition is proved.

\bigskip

\centerline{\bf \S 4. Partial sums of power series with non-negative coefficients.}

\smallskip

\centerline{\bf Main theorem and its consequences}

\smallskip

In the previous section, we relate $\theta_{n}$ and $R_{n}.$
If $f=1,$ then
$$R_{n}=\frac{r_{n}}{\sum\limits_{k=1}^{n}kf_{k}},\eqno(4)$$
where $r_{n}:=\sum\limits_{k=n+1}^{\infty}f_{k}$ is the $n$th tail
of the series.
Note that $\sum\limits_{n=0}^{\infty}r_{n}=
\sum\limits_{k=1}^{\infty}kf_{k}=f^{\prime}.$
It is also well known that for $\alpha\ge 1,$
summability of $n^{\alpha}f_{n}$ is equivalent to
summability of $n^{\alpha-1}r_{n}$.
It is so because
$$\sum\limits_{n=1}^{\infty}n^{\alpha-1}r_{n}=
\sum\limits_{n=2}^{\infty}\Bigl(1+...+(n-1)^{\alpha-1}\Bigr)f_{n}$$
and hence, for $\alpha\ge 1$, by the Euler-Maclaurin estimation of sums by integrals,
we have
$$\sum\limits_{n=2}^{\infty}\frac{(n-1)^{\alpha}}{\alpha}f_{n}\le
\sum\limits_{n=1}^{\infty}n^{\alpha-1}r_{n}\le
\sum\limits_{n=1}^{\infty}\frac{n^{\alpha}}{\alpha}f_{n}.$$
The following proposition relates $\theta_{n}$ and $r_{n}.$

\smallskip

{\bf Lemma 2}. {\sl Assume that $f=1.$ Then for each sufficiently large $n,$
we have}
$$\frac{r_{n}}{n}\le \theta_{n}\le r_{n}.$$

{\bf Proof:} As
$$\sum_{k=1}^{n}kf_{k}\bigl(1+\theta_{n}\bigr)^{k}\le
n\sum_{k=1}^{n}f_{k}\bigl(1+\theta_{n}\bigr)^{k}=n,$$
the RHS of $(3)$
implies that $n\theta_{n}\ge 1-f_{1}-...-f_{n}.$
In particular, $n\theta_{n}\ge 1-f.$ Moreover, if $f=1,$ then we
have $r_{n}\le n\theta_{n}.$

Note that if $f=1,$ then $f^{\prime}>1.$ So,
$\sum\limits_{k=1}^{n}kf_{k}>1$ for each sufficiently large $n.$
As $\theta_{n}\le R_{n},$ this implies that $\theta_{n}\le r_{n}$
when $n$ is large enough.
The lemma is proved.

\smallskip

{\bf Remark 1.} In fact, one can show that a stronger inequality
$$\theta_{n}\ge \hat{\theta}_{n}:=-\frac{\ln \bigl(f_{1}+...+f_{n}\bigr)}{n}$$
holds. This follows from the inequality
$$\sum_{k=1}^{n}f_{k}\bigl(1+\hat{\theta}_{n}\bigr)^{k}\le
\biggl(\sum_{k=1}^{n}f_{k}\biggr)\bigl(1+\hat{\theta}_{n}\bigr)^{n}\le
\biggl(\sum_{k=1}^{n}f_{k}\biggr)e^{\hat{\theta}_{n}n}=1.$$
As
$$-\ln\bigl(f_{1}+...+f_{n}\bigr)=-\ln\bigl(1-(1-f_{1}-...-f_{n})\bigr)\ge
1-f_{1}-...-f_{n},$$
the inequality $\theta_{n}\ge \hat{\theta}_{n}$ implies that
$n\theta_{n}\ge 1-f_{1}-...-f_{n}.$

\smallskip

Inequalities
$\sum\limits_{n=1}^{\infty}n^{\alpha-1}r_{n}\le
\sum\limits_{n=1}^{\infty}n^{\alpha}f_{n}$ and $\theta_{n}\le r_{n}$ for large $n$
imply that the following important proposition holds.

\smallskip

{\bf Corollary 1}. {\sl Assume that $f=1$ and for $\alpha\ge 1,$ we have
$\sum\limits_{n=1}^{\infty}n^{\alpha}f_{n}<\infty.$ Then
$\sum\limits_{n=1}^{\infty}n^{\alpha-1}\theta_{n}<\infty.$ In particular,
if $f^{\prime}<\infty,$ then  $\theta_{n}$ is summable
(i.e. $\sum\limits_{n=1}^{\infty}\theta_{n}<\infty$).}

\smallskip

In turn, if $f=1$ and $f_{k}< C\theta^{k}$ for some $C>0$ and $0<\theta<1,$ then for
sufficiently large $n,$ we have
$$\theta_{n}\le r_{n}\le \frac{C}{1-\theta}\theta^{n+1}.$$
This fact can be reformulated as follows.

\smallskip

{\bf Corollary 2}. {\sl
If $f=1$ and $f_{k}< C\theta^{k}$ for some $C>0$ and $0<\theta<1,$ then
$\theta_{n}< c\theta^{n}$ for some $c>0.$}

\smallskip

It will be explained in the very beginning of Section 7 that
from the point of view of applications
the inverse problem for $\theta_{n}$ and $f_{k}$  is also very important.
Proposition 1 and Lemma 2 (more precisely, the inequality $r_{n}\le n\theta_{n}$)
imply that if $\sum\limits_{n=1}^{\infty}n^{\alpha}\theta_{n}<\infty$
for $\alpha\ge 1,$ then $f=1$ and $\sum\limits_{n=1}^{\infty}n^{\alpha}f_{n}<\infty$.
Moreover, if $\theta_{n}< c\theta^{n}$ for some $c>0$, then
$f=1$ and $f_{n+1}<r_{n}\le n\theta_{n} < cn\theta^{n}.$ The following proposition
(which is interesting in itself and can be considered
as one of the main results of the paper)
allows us to sharp these inequalities.

\smallskip

{\bf Theorem 2}. {\sl
Assume that $f=1.$ Then}
$$\lim\limits_{n\to\infty}\frac{\theta_{n}}{r_{n}}=\frac{1}{f^{\prime}}.$$

{\bf Proof:} As $\theta_{n}\le R_{n}$ and equality $(4)$ holds,
we have
$$\limsup\limits_{n\to\infty} \frac{\theta_{n}}{r_{n}}\le \frac{1}{f^{\prime}}.$$
So, if $f^{\prime}=\infty,$ then the limit is equal to $0.$
Assume now that $f^{\prime} < \infty.$
Then
$$nR_{n}=
n\frac{\sum\limits_{k=n+1}^{\infty}f_{k}}{\sum\limits_{k=1}^{n}kf_{k}}\le
\frac{\sum\limits_{k=n+1}^{\infty}kf_{k}}{\sum\limits_{k=1}^{n}kf_{k}}=o(1)$$
because the series $\sum\limits_{k=1}^{\infty}kf_{k}$ is convergent.
By Theorem 1, from this it follows that $\theta_{n}\sim R_{n}.$
As $\sum\limits_{k=1}^{n}kf_{k}\sim f^{\prime},$ we also have
$\theta_{n}\sim r_{n}/f^{\prime}.$ The theorem is proved.

\smallskip

{\bf Remark 2}. Equality in the statement of Theorem 2 can rewritten in the form
$$\theta_{n}\sim \frac{r_{n}}{\sum\limits_{k=0}^{\infty}r_{k}}$$
and hence, it can be formulated as follows: in the case where $f=1,$
if the sum of all tails is finite, then $\theta_{n}$ is asymptotically equivalent
to the $n$th tail divided by the sum.

\smallskip

Theorem 2 implies that if $f_{k}=a_{\delta}^{-1}k^{-1-\delta},$ where $\delta>1$ and $a_{\delta}$ is the normalizing
multiplier, then
$$\theta_{n}\sim
\frac{\int\limits_{n}^{\infty}x^{-1-\delta}dx}{\sum\limits_{k=1}^{\infty}k^{-\delta}}
\sim \frac{n^{-\delta}}{\delta\zeta(\delta)}.$$

In fact, Theorem 1 also allows us to consider the remaining case $\delta\in (0,1].$
Indeed, if $\delta=1$, then
$$R_{n}\sim
\frac{\int\limits_{n}^{\infty}x^{-2}dx}{\int\limits_{1}^{n}x^{-1}dx}
\sim \frac{1}{n\ln n}.$$
As $nR_{n}\to 0,$ Theorem 1 implies that $\theta_{n}\sim R_{n} \sim 1/n\ln n.$
Note that in the case of $f_{k}=1/k(k+1),$ the same result can be obtained without involving integrals, at all,
because it is well known that $f(1)=1,$
$f_{n}(1)=\sum\limits_{k=1}^{n}1/k(k+1)=
\sum\limits_{k=1}^{n}\bigl(\frac{1}{k}-\frac{1}{k+1}\bigr)=1-\frac{1}{n+1}$
(so, $r_{n}=\sum\limits_{k=n+1}^{\infty}1/k(k+1)=1-f_{n}(1)=1/n+1$) and
$f^{\prime}_{n}(1)=\sum\limits_{k=1}^{n}1/(k+1)=\ln (n+2)+\gamma-1+\gamma_{n},$
where $\gamma$ is the Euler-Mascheroni constant and $\gamma_{n}$ tends to $0$
as $n\to\infty.$

Finally, if $0<\delta<1,$ then
$$R_{n}\sim
\frac{\int\limits_{n}^{\infty}x^{-1-\delta}dx}{\int\limits_{1}^{n}x^{-\delta}dx}
\sim \frac{n^{-\delta}}{\delta}\biggl/\frac{n^{1-\delta}}{1-\delta}
\sim \frac{1-\delta}{\delta} n^{-1}$$
and hence,  $nR_{n}\asymp 1.$ By Theorem 1, we also have
$n\theta_{n}\asymp 1.$ The following question is still open: is it true that
$$\lim\limits_{n\to \infty}n\theta_{n}=
\lim\limits_{n\to \infty}nR_{n}=\frac{1-\delta}{\delta}?$$

{\bf Corollary 3}. {\sl If $\sum\limits_{n=1}^{\infty}n^{\alpha}\theta_{n}<\infty$
for $\alpha\ge 1,$ then $f=1$ and $\sum\limits_{n=1}^{\infty}n^{\alpha+1}f_{n}<\infty$.}

\smallskip

{\bf Proof:}
As $n\theta_{n}\to 0,$ Proposition 1 implies that $f=1.$ Moreover,
by Lemma 2, $n^{\alpha-1}r_{n}$ is summable. In particular, $f^{\prime} <\infty.$
Theorem 2 means that in fact, $n^{\alpha}r_{n}$ is summable.
Since summability of $n^{\alpha}r_{n}$ is equivalent to
summability of $n^{\alpha+1}f_{n},$
we have $\sum\limits_{n=1}^{\infty}n^{\alpha+1}f_{n}<\infty.$
The corollary is proved.

\smallskip

The results obtained allow us to formulate the following conjecture
(as we have seen above, it is true at least for $\alpha\ge 1$).

\smallskip

{\bf Conjecture 1}. {\sl For $\alpha\ge 0,$
summability of $n^{\alpha}\theta_{n}$ is equivalent to $f=1$ and
summability of $n^{\alpha+1}f_{n}.$}

\smallskip

To disprove the conjecture it suffices to find a convergent series
$\sum\limits_{k=1}^{\infty}f_{k}$ with non-negative $f_{k}$ and
$\sum\limits_{k=1}^{\infty}kf_{k}=\infty$
such that the series
$$\sum\limits_{n=n_{0}}^{\infty}
\Biggl(\frac{\sum\limits_{k=n+1}^{\infty}f_{k}}{\sum\limits_{k=1}^{n}kf_{k}}\Biggr),$$
where $n_{0}$ is the smallest $n$ such that $f_{n}>0,$
is convergent.
If there is no such series, then in our opinion, a possible disproof of the conjecture
can be technically difficult enough.

\smallskip

{\bf Corollary 4}. {\sl  If
$\theta_{n}< c\theta^{n}$ for some $c>0$ and $\theta\in (0,1),$
then $f=1$ and
$f_{n}< C\theta^{n}$ for some $C>0.$}

\smallskip

{\bf Proof:} As
$\sum\limits_{n=1}^{\infty}n\theta_{n}<\infty,$ by Corollary 3, we have
$f=1$ and $f^{\prime}<\infty.$
So, by Theorem 2, $r_{n}\sim f^{\prime}\theta_{n}.$
This implies that there exists $\delta>0$ such that $r_{n}\le c(1+\delta)f^{\prime}\theta^{n}.$ Since
$f_{n}\le r_{n-1},$ we also have $f_{n}\le
\frac{c(1+\delta)f^{\prime}}{\theta}\theta^{n}.$
The corollary is proved.

\bigskip

\centerline{\bf \S 5. Finite truncations of infinite non-negative Hessenberg matrices}

\smallskip

Recall that our main goal is to relate recurrent and asymptotic properties
of an infinite irreducible non-negative matrix.
The following  examples show that generally speaking, there are no direct
relations between them.

Let $\vec{\xi}$ be an infinite stochastic vector and $\vec{1}$ be the infinite
all ones vector. Consider the corresponding infinite rank one stochastic matrix
$S=\vec{1}\vec{\xi}^{\top}.$  As
$S^{2}=\vec{1}\bigl(\vec{\xi}^{\top}\vec{1}\bigr)\vec{\xi}^{\top}=
\vec{1}\vec{\xi}^{\top}=S,$ we have
$\sum\limits_{p=0}^{\infty}S^{p}z^{p}=I+zS/(1-z).$
In particular, this means that $\lambda(S)=1$ and $S$ is strongly positive recurrent.
If $\vec{\xi}_{n}$ and $\vec{1}_{n}$ are the
$n$th truncations of $\vec{\xi}$ and  $\vec{1},$ respectively, (so,
$\vec{\xi}_{n}$ is a substochastic vector of size $n$ and
$\vec{1}_{n}$
is the all ones vector of size $n$), then the $n$th truncation $S_{n}$ of $S$
coincides with $\vec{1}_{n}\vec{\xi}^{\top}_{n}.$  Obviously, $\vec{1}_{n}$ is
its Perron eigenvector and hence, its Perron eigenvalue equals
$\vec{\xi}^{\top}_{n}\vec{1}_{n}=<\vec{\xi}_{n},\vec{1}_{n}>=
\sum\limits_{k=1}^{n}\vec{\xi}_{n}(k).$  This means that
$$\lambda(S)-\lambda(S_{n})=\vec{\xi}^{\top}\vec{1}-
\vec{\xi}^{\top}_{n}\vec{1}_{n}=\sum\limits_{k=n+1}^{\infty}\vec{\xi}_{n}(k).$$
So, as the tail of a convergent series can sufficiently slow converge to zero,
the same also holds for the difference $\lambda(S)-\lambda(S_{n}).$
In particular, if $\vec{\xi}(k)=k^{-1-\epsilon}/\zeta(1+\epsilon),$ where $\epsilon>0,$
then $\lambda(S)-\lambda(S_{n})\sim n^{-\epsilon}/\epsilon \zeta(1+\epsilon).$

By definition, a matrix is {\sl almost nilpotent} if some principal
submatrix of finite co-order is nilpotent (i.e. some of its powers equals
the zero matrix).
One can show that a non-negative matrix is
almost nilpotent iff for its digraph $\Cal{D},$
there exists a finite vertex-subset $W$ such that
the lengths of all walks on the digraph $\Cal{D}-W$ are uniformly bounded from above.
In this case, the digraph $\Cal{D}-W$ has no (directed) cycles, at all.
\footnote[3]{By definition, a cycle is a (sub)digraph, but one can also
consider it as a closed walk in which only the first and last vertices
can be the same.}
So, an irreducible non-negative matrix will be almost nilpotent iff
its (strong) digraph $\Cal{D}$ admits a finite cycle transversal
$W$ and the lengths of all cycles of $\Cal{D}$ are uniformly bounded from above.
It was shown in [19] that for an irreducible
truly substochastic almost nilpotent matrix $S,$  we have $\lambda(S)<1$
\footnote[4]{Note that if a stochastic  matrix $S$ is almost nilpotent,
then $\lambda(S)=1.$}
(in other words, $S$ is diagonally similar to a substochastic matrix
whose row sums are uniformly bounded away from $1$). In turn, this means that
if an irreducible non-negative matrix $M$ is almost nilpotent, then it is
strongly positive recurrent (see [19]). In its spectral, analytic and recurrent properties,
such a matrix is very close to a finite one.
In particular, all entries of $\sum\limits_{p=0}^{\infty}M^{p}z^{p}$ are also rational functions.
However, even in this case,
the difference $\lambda(M)-\lambda_{n}(M)$ can converge to zero sufficiently slow
(see Example 2 in [19]).

A matrix is called {\sl lower(upper)-Hessenberg}
if all its entries above (below) the first superdiagonal (subdiagonal) are zero.
Obviously, the latter is the transpose of the former.
Note that $\lambda(M^{\top})=\lambda(M),$
$\lambda_{n}(M^{\top})=\lambda_{n}(M),$ and $f(M^{\top},z)=f(M,z),$ where
$M^{\top}$ is the transpose of $M,$ and hence, asymptotic and recurrent properties
of $M$ and $M^{\top}$ are the same.
By this reason, we can only consider a lower Hessenberg matrix.
Denote it by $H.$
If $H$ is irreducible, then it is {\sl unreduced},
i.e. all its entries on the first superdiagonal are non-zero.
The following proposition states that good recurrent properties of $H$
imply that $H$ also has nice asymptotic properties.

\smallskip

{\bf Theorem 3}.
{\sl Let $H$ be a one-sided infinite irreducible Hessenberg
matrix with non-negative entries.
If $H$ is positive recurrent or strongly positive recurrent,
then $\lambda(H)-\lambda(H_{n})$  is
summable or convergent to zero at a geometric rate, respectively.}

\smallskip

{\bf Proof:}
For a given vertex $v$ of the digraph  $\Cal{D}$ of $M,$
let $B(v,p)=\{w\in V(\Cal{D}): dist(v,w)\le p\},$
where $dist(v,w)$ is the distance from $v$ to $w$,
i.e. the length of a shortest path from $v$ to $w$ in $\Cal{D}.$
One can easily see that the condition
"$f_{n}(M,z)$ is a subseries of $f(M_{n},z)$ for each $n\ge 1$"
under which we can use inequality $(1)$
holds
in the case where $|B(v,n-1)|=n$ and $I(M_{n})=B(v,n-1).$
(It is so because
any closed walk of length $n$ starting and ending at $v$
in the digraph $\Cal{D}$ of $M$ can walk only on the sibdigraph $\Cal{D}_{n}$
induced by the vertex-set $B(v,n-1)$.)
It is not difficult to check that
for the digraph $\Cal{D}$ of $H$ with $I(H)=\Bbb{N},$
the vertex $i$ can only dominate vertices in the set $\{1,...,i+1\}.$
This means that $B(1,n-1)=\{1,...,n\}$ for the digraph $\Cal{D}$
and hence, we can use inequality $(1)$  for $M=H$ and $v=1.$

According to Corollary 1,
if $f(H,R(H))=1$ and $f^{\prime}(H,R(H))< \infty$ (i.e. $H$ is positive recurrent),
then $R_{n}(H)-R(H)$ is summable. By $(1),$
the same also holds for the difference $\lambda(H)-\lambda(H_{n}).$
In turn,
if $f(H,r(H))>1$ (i.e. $H$ is strongly positive recurrent),
then by Corollary 2 and inequality $(1),$ the difference $\lambda(H)-\lambda(H_{n})$ converges to zero exponentially fast.
The theorem is proved.

\smallskip

The following two sections are devoted to extreme examples of
an unreduced lower Hessenberg matrix. Recall that for such a matrix,
all entries of the first superdiagonal are positive.
In the first case, the other positive entries can be placed only at the first subdiagonal
and in the second one, they can be located only in the first column.

\bigskip

\centerline{\bf \S 6. Finite truncations of infinite non-negative tridiagonal matrices}

\smallskip

The simplest (and most important) example of a Hessenberg matrix
is a {\sl tridiagonal matrix} $T.$
By definition, only its main diagonal, first subdiagonal and first superdiagonal
can have non-zero entries. Symmetric tridiagonal matrix is called a {\sl Jacobi matrix}
and is usually denoted by $J.$
Each $T$ all of whose entries on the first subdiagonal
and superdiagonal are positive is diagonally similar to
the Jacobi matrix $J$ with entries $J(k,k+1)=J(k+1,k)=\sqrt{T(k,k+1)T(k+1,k)}:$
$J=DTD^{-1},$ where $D$ is the diagonal matrix with positive entries
$D(1,1)=1$ and $D(k,k)=\sqrt{T(1,2)...T(k-1,k)}/
\sqrt{T(k,k-1)...T(2,1)},$ where $k\ge 2.$
This allows us to apply the spectral theory of bounded self-adjoint operators
to tridiagonal matrices with non-negative entries.

The point is that
if $M$ is symmetric and $\lambda(M)<\infty,$  then
the action of $M$ on the corresponding Hilbert space $\ell^{2}$
induces a bounded self-adjoint operator whose spectral radius is equal to $\lambda(M).$
(For convenience, we denote this operator by the same symbol $M.$)
Moreover, the point $\lambda=\lambda(M)$ is the right edge of the spectrum of $M.$

Strictly speaking, recurrence and transience are not spectrally distinguishable.
That is, there exist transient and (null-)recurrent matrices for which
the corresponding bounded self-adjoint operators are unitarily equivalent.
As example, one can take the free Jacobi matrix (by definition,
all its diagonal entries are zeros and each entry on the first subdiagonal
and first superdiagonal is equal to one; in other words, it is
the adjacency matrix of the one-sided infinite path)  and the matrix obtained
from the free Jacobi matrix by multiplying the entries of its first row and column by $\sqrt{2}.$
The first matrix is transient
and the other is recurrent. However,
according to Corollary 5.2 [9],
the corresponding bounded self-adjoint operators
are unitarily equivalent
(their spectra are absolutely continuous and coincide with the closed interval $[-2,2]$).

Fortunately, we can characterize both positive recurrence
and strong positive recurrence of $M$ in terms of the spectral properties of the
corresponding self-adjoint operator. In particular, $M$ is positive recurrent if and only if $\lambda(M)$ is an eigenvalue
of the operator (or, the same, belongs to
its point spectrum, that is, there exists a (eigen)vector $\vec{\xi}\in \ell^{2}$
such that $M\vec{\xi}=\lambda(M)\vec{\xi}$). In turn, $M$ is strongly positive recurrent
if and only if $\lambda(M)$ is a simple eigenvalue (i.e. an isolated eigenvalue of
multiplicity one) of the operator.

The following fact is well known (for instance, see [2]):
if there is a gap between
$\lambda(J)$ and the rest part of the spectrum of a Jacobi operator $J,$ then
$\lambda(J_{n})$ converges to $\lambda(J)$ exponentially fast and
the base of exponent of the rate of this convergence depends on the gap.
Theorem 3 also gives us the information on the rate of
convergence of $\lambda(J_{n})$ to $\lambda(J)$ in the case where
$\lambda(J)$ belongs to the point spectrum, but there is no gap between it
and the remainder.

\smallskip

{\bf Theorem 4.}
{\sl Let $J$ be an irreducible Jacobi matrix with non-negative entries.
If $\lambda(J)$ is an eigenvalue of the self-adjoint
operator induced by the action of $J$ on $\ell^{2},$ then
$\lambda(J)-\lambda(J_{n})$ is summable.}

\smallskip

Unfortunately, the converse is not true. Even the most known example
of a Jacobi matrix shows this.
Indeed, if $J$ is the free Jacobi matrix,
then $\lambda(J)=2$ and $\lambda(J_{n})=2\cos\frac{\pi}{n+1}$
(see, for instance, [20]). So, $\lambda(J)-\lambda(J_{n})\sim
\frac{\pi^{2}}{n^{2}}.$ In particular, this means that the difference
is summable. However, $\lambda(J)$ is not contained in the point spectrum
because the matrix $J$ is transient.

In fact, even exponentially fast convergence of $\lambda(J_{n})$ to $\lambda(J)$
does not imply that $J$ is recurrent. To show this, for a decreasing sequence $\delta_{1},...,\delta_{k},...$
of positive numbers belonging to $(0,1),$ let us take the tridiagonal matrix $T$
with positive entries $T(k,k+1)=1-\delta_{k}$ and $T(k,k-1)=\delta_{k}$
when $k$ is odd, and $T(k,k+1)=\delta_{k}$ and $T(k,k-1)=1-\delta_{k}$
when $k$ is even. Obviously, the first row sum
equals $1-\delta_{1}<1$ and the other row sums are equal to $1$ exactly. So,
$T$ is a truly substochastic matrix. In particular, $\lambda(T)\le 1.$
On the other hand,
$$\lambda(T)> \lambda(T_{n})\ge
\sqrt{T(n,n-1)T(n-1,n)}=$$
$$\sqrt{\bigl(1-\delta_{n}\bigr)\bigl(1-\delta_{n-1}\bigr)}\ge 1-\delta_{n-1}$$
when $n$ is even.
Hence, if $\delta_{n}$ tends to $0$ as $n\to\infty$, then $\lambda(T)=1.$
It is well known that the sum of positive powers of an irreducible truly substochastic matrix
is entrywise convergent (see [16]). So, $T$ is transient.
Moreover, for a positive decreasing function $g(n)>0$ tending to $0,$ we can set
$\delta_{n-1}=g(n+1).$ Then $\lambda(T)-\lambda(T_{n})\le g(n).$
The same inequality will hold if we pass to the (transient) Jacobi matrix $J$
associated with $T.$
So, generally, the rate of convergence of $\lambda_{n}(T)$ to $\lambda(T)$ does not allow us
to determine the recurrent properties of $T.$

\bigskip

\centerline{\bf \S 7. Finite truncations of infinite Leslie matrices}

\smallskip

According to [20], if the behaviour of the original infinite matrix
is sufficiently well known to yield strong positive recurrence, then, generally
speaking, convergence results are of little practical importance. It is much more
important to know for which matrices $M$ fast convergence of $\lambda_{n}(M)$ to $\lambda(M)$
implies strong positive recurrence of $M$.

To answer this natural question, we return to general Hessenberg matrices and
note that the equality $f(H_{n},z)=f_{n}(H,z)$ holds
for each natural $n$ iff for the digraph $\Cal{D}$ of $H,$
the vertex $i$ can only dominate the next vertex $i+1$ and maybe, the first
vertex $1.$
In other words, only entries of the first superdiagonal
and the first column of $H$ can be positive.
The transpose of such $H$ is called {\sl a Leslie matrix} and is usually denoted by $L.$
We see that $R(L_{n})=R_{n}(L).$ Moreover,
$\lambda(L_{n})=1/R(L_{n})$ because the vertex
$1$ belongs to the unique non-trivial strong component of the digraph of $L_{n}$
when $n$ is large enough.
Thus, $\lambda(L_{n})=1/R_{n}(L)$ and hence,
$$\lambda(L)-\lambda(L_{n})\sim
\frac{R_{n}(L)-R(L)}{R(L)^{2}}$$
(cp. with $(1)$ for general $M$).
This fact and the results of Sections 3 and 4
(namely, Proposition 1, Corollary 3 and Corollary 4) imply the following
important theorem.

\smallskip

{\bf Theorem 5}. {\sl Let $L$ be an infinite Leslie matrix.
If $n\bigl(\lambda(L)-\lambda(L_{n})\bigr)$  is bounded away from above
or summable (i.e. the sum of $n\bigl(\lambda(L)-\lambda(L_{n})\bigr)$ over all $n$ is finite)
or convergent to zero at a geometric rate,
then $L$ is recurrent or positive recurrent or strongly positive recurrent,
respectively.}

\smallskip

Theorems 3 and 5 imply that strong positive recurrence of $L$ is equivalent
to exponentially fast convergence of $\lambda(L)-\lambda(L_{n})$ to $0.$
If the statement of Conjecture 1 is true, then
positive recurrence of $L$ is equivalent to summability of $\lambda(L)-\lambda(L_{n}).$
Note that Proposition 1 implies that
for transient $L,$ the difference $n\bigl(\lambda(L)-\lambda(L_{n})\bigr)$
always tends to infinity (this fact was used in the proof of Theorem 5).
As for any power series $f(z)$ with non-negative coefficients and
zero constant term, there exists a Leslie matrix $L$ with $f(L,z)=f(z),$ with the use of
the example given in Section 3, one can construct a (null-)recurrent Leslie matrix
$L$ for which $n\bigl(\lambda(L)-\lambda(L_{n})\bigr)\to \infty.$ So, the results
obtained in the present paper do not allow us to distinguish transience and
(null-)recurrence even in the (simplest) case of a Leslie matrix.

In Section 5, we gave the definition of an almost nilpotent matrix.
By analogy, a matrix is {\sl almost quasi-nilpotent} if some principal
submatrix of finite co-order is quasi-nilpotent (i.e. its intrinsic spectral
radius equals $0$). One can show that a non-negative matrix is
almost quasi-nilpotent iff its digraph $\Cal{D}$ admits a finite cycle transversal.
So, a Leslie matrix is a natural example of an almost quasi-nilpotent matrix.
(Recall that each cycle of its digraph contains the first vertex.)
In contrast to an almost nilpotent matrix, an almost quasi-nilpotent
matrix can be transient.
We conjecture that $n\bigl(\lambda(M)-\lambda_{n}(M)\bigr)\to \infty$
for an arbitrary transient almost quasi-nilpotent matrix $M.$
At the moment, we can only guarantee that in this case,
the difference $n\bigl(\lambda(M)-\lambda_{n}(M)\bigr)$ is bounded away from zero (see [19]).

\smallskip

For $\beta >0,$ an irreducible non-negative matrix $M$ is $\beta$-recurrent if
$$\sum\limits_{\gamma\in \Cal{SCW}({\Cal D},v)}M(\gamma)R(M)^{\ell(\gamma)}=1$$
and
$$\sum\limits_{\gamma\in \Cal{SCW}({\Cal D},v)}\ell(\gamma)^{\beta}
M(\gamma)R(M)^{\ell(\gamma)}<\infty$$
for some (and hence, any) $v\in V({\Cal D}).$
By analogy with Markov chains, for $\alpha >0,$
we say that a positive recurrent matrix $M$ is $\alpha$-ergodic if for each
$v\in I(M)$ and $w\in I(M),$ there exists a positive constant $C(v,w)<\infty$ such that
$$\Big|\frac{M^{p}(v,w)}{\lambda(M)^{p}}-\xi(v)\eta(w)\Big|< \frac{C(v,w)}{p^{\alpha}},$$
where $\xi(v)$ and $\eta(w)$ are the corresponding entries of a right and left positive eigenvectors
$\vec{\xi}$ and $\vec{\eta}$ of $M$
associated with $\lambda(M)$ such that their scalar product is equal to one, i.e.
$\vec{\xi}^{\top}\vec{\eta}=1.$
The main result of [15] (see Theorem 3 therein) implies that if for $\beta>1,$
$M$ is $\beta$-recurrent, then it must be $(\beta-1)$-ergodic. This fact and Corollary 3
mean that if $\sum\limits_{n=1}^{\infty}n^{\beta}\bigl(\lambda(L)-\lambda(L_{n})\bigr)<\infty$
for some $\beta\ge 1,$ then the Leslie matrix $L$ is $\beta$-ergodic.

In the case where $\lambda(M)<\infty,$ we can consider
two spectra associated with $M.$ One of them is induced by the action of $M$
on some Banach space of infinite sequences and the other can be defined as the limit set
of eigenvalues of finite principal submatrices of $M.$ The former is mainly used in pure mathematics and the latter
is more preffered in applications (see, for instance, [8]). In particular, Beckmann, McGuire, and Winsten
state in reference to a special type of queueing matrix in [1] (see page 42), that
"The matrix is infinite, so it has to be truncated. It can be proved that this type of
truncation can still give approximations to the ergodic probabilities of the infinite
matrix, however". The first proposition can be considered as the main slogan of our work
and the epigraph to the present paper.

We say that a point $\lambda$ belongs to the {\sl intrinsic spectrum } $Spec(M)$ of $M$ if
$\lambda$ is a limit point of eigenvalues of finite principal submatrices of $M.$
In turn, a point $\lambda$ belongs to the {\sl essential intrinsic spectrum }
$Spec_{ess}(M)$ of $M$ if the counting function "the number of eigenvalues of $S$ in $U$" is not
bounded on the set of all finite principal submatrices $S$ of $M$ for each open
neighborhood $U$ of $\lambda.$

The spectral properties of an infinite Leslie matrix $L$
and its $n$th section $L_{n}$ were considered
in [7]. The Euler-Lotka equation written in the form
$$\det(I-zL_{n})=1-f_{n}(L,z)\eqno(5)$$
allows us to convert the well-known results on zeros of partial sums of power series
in purely spectral propositions. Indeed,
by $(5),$ zeros of $1-f_{n}(L,z)$ (and only they!) are the reciprocals of
non-zero eigenvalues of $L_{n}.$
The classical Jentzsch theorem [10] states that each point
lying on the boundary of the circle of convergence of a power series
is a limit point of zeros of its partial sums.
Hence, the circle $|\lambda|=1/r(L),$
where $r(L)$ is the radius of convergence of $f(L,z),$
is contained in $Spec(L).$

Let
$n\bigl(f_{n};B_{\alpha}(0;r(L);\epsilon)\bigr)$ be the number of
zeros of $1-f_{n}(L,z)$ in the domain
$$B_{\alpha}(0;r(L);\epsilon)=\{z\in \Bbb{C}: r(L)-\epsilon<|z|<r(L)+\epsilon,\ 0<\arg\ z<\alpha\}.$$
By the Szego theorem [23],
for any given $\epsilon>0$ and $\alpha>0,$ we have
$$\limsup\limits_{n\to\infty}\frac{n\bigl(f_{n};
B_{\alpha}(0;r(L);\epsilon)\bigr)}{n}=\frac{\alpha}{2\pi}.$$
So, by $(5),$
the circle $|\lambda|=1/r(L)$ is also contained in $Spec_{ess}(L).$
From this and [18] it follows that $L$ is strongly positive recurrent if and only if
any given sufficiently small neighborhood of $\lambda(L)$ contains exactly one
eigenvalue of $L_{n},$ namely, $\lambda(L_{n}),$ for any sufficiently large $n.$
In other words, $L$ is strongly positive recurrent
if and only if the Perron eigenvalue of its $n$th truncation $L_{n}$ is uniformly separated
from the rest part of the spectrum of $L_{n}.$

Obviously, $\lambda(M)$ is the supremum of the absolute values of points
belonging to $Spec(M).$ Similarly, one can define $\lambda_{ess}(M)$ as the
supremum of the absolute values of
points contained in $Spec_{ess}(M).$ We conjecture that the Nussbaum
type formula (see [14]) also holds for $\lambda_{ess}(M):$
\footnote[5]{Note that in [22], the RHS of the equality presented below
is called the essential spectral radius.}
$$\lambda_{ess}(M)=\inf\{\lambda(N): \Cal{D}(N)=\Cal{D}(M),$$
$$N(v,w)\neq M(v,w)
\text{ for finitely many pairs } (v,w)\}.\eqno(6)$$
In the case of a Leslie matrix $L,$ if
only finitely many positive entries of $L$ are changed (to positive values), then
for any sufficiently large $p,$ the coefficient of $z^{p}$ in $f(L,z)$
is multiplied by some positive constant not depending on $p$
and hence,
such perturbations do not change the radius of convergence of the
first return generating function.
Moreover, if they tend to zero, then the parameter of convergence of the
corresponding Leslie matrix tends (or even is equal) to $r(L).$
So, for $M=L,$ the RHS of $(6)$ is equal to $1/r(M).$
\footnote[6]{In the general case, this also holds if $f(M,r(M))<\infty.$
We think that in fact, the equality always takes place
when the Pringsheim singularity of $f(M,z)$ at $z=r(M)$ is not a pole.}
On the other hand, by the Jentzsch-Szego theorem and Hurwitz's theorem,  we have
$\lambda_{ess}(L)=1/r(L).$ Thus, the Nussbaum type formula holds at least for the case of a Leslie matrix.

\bigskip

\centerline{\bf \S 8. Concluding remarks}

\smallskip

Our application of the results on zeros of partial sums of power series to
finite truncations of an irreducible (and hence, unreduced) lower-Hessenberg matrix $H$
(whose index-set coincides with the set of positive integers) is based on the simple fact:
for each natural $n\ge 1,$ the vertex $n$ of the digraph of $H$ is the only vertex
placed at distance $n$ from the first vertex $1.$
A simple modification of
the arguments of the proof of Theorem 3 allows us to generalize it to the case
where the digraph $\Cal{D}$ of an irreducible non-negative matrix $M$
has the following property $(*)$:

for some given vertex $v$ of $\Cal{D},$
the number of vertices placed at distance $p$ from $v$ is bounded from above
by some positive constant $k$ not depending on $p.$ In other words $|S(v,p)|\le k$
for each $p\ge 1,$ where $S(v,p):=\{w\in V(\Cal{D}): dist(v,w)=p\}.$

Indeed, let $B(v,p)=\{w\in V(\Cal{D}): dist(v,w)\le p\}$ and
$n(p)=|B(v,p)|.$
For $n=n(p),$ we set $V(n)=B(v,p)$ and for $n(p)<n+1<n(p+1),$
we assume that $V(n+1)=V(n)+$ a new vertex of $S(p+1).$
Denote by $M_{n}$ the principal submatrix  of order $n$
whose index-set coincides with $V(n).$
Obviously, for each $n(p)\le n <n(p+1),$
the inequality $R(M_{n})\le R(M_{n(p)})$ holds.
Each (closed) walk of length at most $p$
starting at $v$ walks on $B(v,p),$ i.e. on the digraph of $M_{n(p)}.$
This implies that $f(M_{n(p)},z)\ge f_{p}(M,z)$ and hence,
$R(M_{n(p)})\le R_{p}(M).$
As by the assumption,
$n(p+1)-n(p)\le k$ for each $p\ge 0$ and $n(0)=1,$
we have $n(p)\le kp+1.$
So, if $R_{p}(M)-R(M)\le C\theta^{p}$ for some $C>0$ and $\theta\in (0,1),$
then for $n(p)\le n <n(p+1),$
$$R(M_{n})-R(M)\le R(M_{n(p)})-R(M)\le R_{p}(M)-R(M)\le C\theta^{p}$$
$$\le C\theta^{\frac{n(p)-1}{k}}=C\theta^{\frac{n(p)-n-1}{k}}
\theta^{\frac{n}{k}}\le C\theta^{-\frac{n(p+1)-n(p)}{k}}
\theta^{\frac{n}{k}}
\le C \theta^{-1} \theta^{\frac{n}{k}}=
\frac{C}{\theta}\bigl(\theta^{\frac{1}{k}}\bigr)^{n}.$$
As $$\lambda(M)-\lambda(M_{n})\le \frac{R(M_{n})-R(M)}{R(M)R(M_{n})}\le
\frac{R(M_{n})-R(M)}{R(M)^{2}},$$
strong positive recurrence of $M$ implies that
$\lambda(M)-\lambda_{n}(M)$ converges to $0$ exponentially fast.
Moreover,
$$\sum\limits_{n=1}^{\infty}\bigl(R(M_{n})-R(M)\bigr)=
\sum\limits_{p=0}^{\infty}\sum\limits_{t=0}^{n(p+1)-n(p)-1}
\bigl(R(M_{n(p)+t})-R(M)\bigr)$$
$$\le \sum\limits_{p=0}^{\infty} \bigl(n(p+1)-n(p)\bigr)
\bigl(R(M_{n(p)})-R(M)\bigr)
\le
k\sum\limits_{p=0}^{\infty}\bigl(R_{p}(M)-R(M)\bigr).$$
If the last sum is convergent, then the same is true for
$\sum\limits_{n=1}^{\infty}\bigl(R(M_{n})-R(M)\bigr)$ and hence, also for
$\sum\limits_{n=1}^{\infty}\bigl(\lambda(M)-\lambda(M_{n})\bigr).$
So, positive recurrence of $M$ implies that $\lambda(M)-\lambda_{n}(M)$ is summable.

In particular, the statement
of Theorem 3 also holds for a one-sided infinite irreducible unreduced non-negative almost
triangular matrix. By definition,
all its entries above some (say, the $k$th) superdiagonal (or below some subdiagonal)
equal zero (according to Proposition A.4 in Appendix A.2,
if its entries are uniformly bounded from above, then it has finite instrinsic spectral
radius and hence, we can consider its recurrent properties), while
all entries lying between the principal diagonal and the $(k+1)$th superdiagonal (subdiagonal) are positive.
In the first case, for each $p\ge 2,$ the set
$S(1,p)$ coincides with $\{(p-1)k+1,..,(p-1)k+k-1,pk\}$
and hence, $|S(1,p)|=k.$

The arguments presented above imply that the statement of Theorem 4 will hold
for an irreducible symmetric non-negative band matrix
(in particular, for a two-sided infinite Jacobi matrix:
in this case, $|S(0,p)|=2$ for each $p\ge 1$).
Morever, it remains to be true
for an irreducible symmetric non-negative matrix $M$
such that each of its rows contains only finite number
of positive entries and only a finite number of them
can contain more than two positive entries. In this case, the graph $\Cal{G}$ of $M$
is locally finite and only finitely many of its vertices can have degree at least three.
Any such graph is obtained from some finite connected graph $\Cal{F}$ by attaching
finitely many one-sided infinite paths to each of its vertices
(the spectral properties of such graphs are considered, for instance, in [6] and [13]).
If we attach $k$ one-sided
infinite paths to $\Cal{F},$ then for sufficiently large $p,$ the number of vertices placed
at distance $p$ from a given vertex is equal to $k$ exactly. So, the property $(*)$ also holds for $\Cal{G}$
and we can apply our generalization of Theorem 3. In particular, if $M$ is the
adjacency matrix of such $\Cal{G}$  and $\Cal{G}$ is not isomorphic
to the ray $R$ (i.e. the one-sided infinite path $P_{\infty}$), the line $L$
(i.e. the two-sided infinite path $\Bbb{Z}$) or the generalized star $S_{1,1,\infty}$
obtained from $R$ by attaching a pendant edge to it at distance one from its pendant vertex,
then $\lambda(M)>2$ (see [9]), while $\lambda(M-\Cal{F})=2,$
where $M-\Cal{F}$ is the adjacency matrix of the (sub)graph $\Cal{G}-\Cal{F},$
and hence, $M$ is strongly positive recurrent. This means that
the maximum Perron root of a subgraph of order $n$ of $\Cal{G}$ converges to
the spectral radius of $\Cal{G}$ (i.e. to $\lambda(M)$) exponentially fast.

\medskip

{\bf Acknowledgements}

\smallskip

The author is grateful to M. Derevyagin, F. Gosselin, and A. Hansen
for their answers to the questions posed to them by him.

\bigskip

\centerline{\bf Appendix A.1. General facts on zeros of partial sums of power series}

\smallskip

Let $f(z):=\sum\limits_{k=0}^{\infty}f_{k}z^{k}$ be a power series with
$\sum\limits_{k=0}^{\infty}k|f_{k}|<\infty.$
Assume that $f:=\sum\limits_{k=0}^{\infty}f_{k}=0$ and
$f^{\prime}:=\sum\limits_{k=0}^{\infty}kf_{k}\neq 0.$
Let $1+\delta_{n}$ be a zero of $f_{n}(z):=\sum\limits_{k=0}^{n}f_{k}z^{k}$ closest to $z=1$
and
$$R_{n}:=-f_{n}(1)/f_{n}^{\prime}(1)=
-\frac{\sum\limits_{k=0}^{n}f_{k}}{\sum\limits_{k=1}^{n}kf_{k}}$$
be the first Newton approximant to $\delta_{n}.$
(Note that as $\sum\limits_{k=0}^{\infty}kf_{k}\neq 0,$
we also have $\sum\limits_{k=1}^{n}kf_{k}\neq 0$ when $n$ is sufficiently
large and hence, $R_{n}$ is well defined for all such $n.$)
By the Cauchy-Hadamard formula, for the
radius of convergence $r$ of $\sum\limits_{k=0}^{\infty}f_{k}z^{k},$
we have $r\ge 1.$ The following proposition states that if $r>1,$ then
$\delta_{n}$ is asymptotically equal to $R_{n}.$
(Note that $\delta_{n}\to 0$ and
$\delta_{n}=0$ iff $R_{n}=0.$)

\smallskip

{\bf Proposition A.1}.
{\sl Assume that $r>1,$ $f=f(1)=0,$  and $f^{\prime}=f^{\prime}(1)\neq 0.$
Then}
$$\delta_{n}\sim R_{n}.$$

{\bf Proof:} Note that
$$-\sum\limits_{k=0}^{n}f_{k}-\delta_{n}\sum\limits_{k=1}^{n}kf_{k}=$$
$$f_{n}(1+\delta_{n})-f_{n}(1)-f_{n}^{\prime}(1)\delta_{n}=
\int\limits_{1}^{1+\delta_{n}}f_{n}^{\prime}(z)-f_{n}^{\prime}(1)dz.$$
Obviously,
$$f_{n}^{\prime}(z)-f_{n}^{\prime}(1)=
f_{n}^{\prime}(z)-f^{\prime}(z)+
f^{\prime}(z)-f^{\prime}(1)+
f^{\prime}(1)-f_{n}^{\prime}(1).$$
By Hurwitz's theorem, $|\delta_{n}|\to 0$ as $n\to\infty.$
So, for given $\delta \in (0,r-1)$ and
sufficiently large $n,$  the inequality $|\delta_{n}|<r-\delta-1$ holds.
Hence, for each $z\in [1,1+\delta_{n}],$ we have
$$|f_{n}^{\prime}(z)-f^{\prime}(z)|=|\sum\limits_{k=n+1}^{\infty}kf_{k}z^{k}|\le
\sum\limits_{k=n+1}^{\infty}k|f_{k}|(r-\delta)^{k}.$$
As the series $\sum\limits_{k=1}^{\infty}k|f_{k}|(r-\delta)^{k}$ is convergent,
the last sum tends to zero. So, the difference $f_{n}^{\prime}(z)-f^{\prime}(z)$
uniformly (on $[1,1+\delta_{n}]$) converges to zero. The same also holds for
$f^{\prime}(z)-f^{\prime}(1)$ (note that $f^{\prime}(z)$ is analytic in the disk
of center $z=1$ and radius $r-1-\delta$) and $f^{\prime}(1)-f_{n}^{\prime}(1)=
\sum\limits_{k=n+1}^{\infty}kf_{k}$ (recall that
$\sum\limits_{k=1}^{\infty}k|f_{k}|<\infty$). Thus,
$$\Big|\int\limits_{1}^{1+\delta_{n}}f_{n}^{\prime}(z)-f_{n}^{\prime}(1)dz\Big|
\le \max\limits_{z\in [1,1+\delta_{n}]}|f_{n}^{\prime}(z)-f_{n}^{\prime}(1)|
|\delta_{n}|=o(1)|\delta_{n}|=o(|\delta_{n}|).$$
The proposition is proved.

\smallskip

{\bf Corollary A.1}.
{\sl If $r>1,$ $f=f(1)=0,$  and $f^{\prime}=f^{\prime}(1)\neq 0,$
then}
$$\delta_{n}\sim \frac{\sum\limits_{k=n+1}^{\infty}f_{k}}{\sum\limits_{k=0}^{\infty}kf_{k}}.$$

{\bf Conjecture A.1}. {\sl The statement of Corollary A.1 also holds
even if $r=1$ (recall that we assume that $\sum\limits_{k=1}^{\infty}k|f_{k}|<\infty;$
moreover, as above, $f=0$ and $f^{\prime}\neq 0$).}

\smallskip

Corollary A.1 implies that if $r>1$ and $z=1$ is a simple zero of $f(z),$
then for each $\delta\in (0,r),$
we have $|\delta_{n}|=o\bigl((r-\delta)^{-n}\bigr).$
In this case, we say that $\delta_{n}$
converges to $0$ at a geometric rate with base at least $r^{-1}.$
The following proposition settles the case where $z=1$ is a zero of
arbitrary order (so, the equality $f^{\prime}=0$ can take place).

\smallskip

{\bf Proposition A.2}.
{\sl Assume that $r>1$ and $z=1$ is a zero of order $p$ of $f(z).$
Then $p$ zeros of $f_{n}(z)$ converge to $1$ at a geometric rate
with base at least $\root{p}\of{1/r}.$}

\smallskip

{\bf Proof:} By Hurwitz's theorem, $p$ zeros of $f_{n}(z)$ converge to $1.$
Take any of them and denote it by $1+\delta_{n}$ (so, $f_{n}(1+\delta_{n})=0$). For sufficiently
large $n$ and small $\delta >0$ such that $\frac{r-\delta}{1+\delta}>1$ and
$|\delta_{n}|<\delta$ (so, $|1+\delta_{n}|<1+\delta$), we have

$$\biggl(\frac{r-\delta}{1+\delta}\biggr)^{n}\Big|f(1+\delta_{n})\Big|=
\biggl(\frac{r-\delta}{1+\delta}\biggr)^{n}
\Big|f_{n}(1+\delta_{n})+
\sum\limits_{k=n+1}^{\infty}f_{k}(1+\delta_{n})^{k}\Big|\le$$
$$\biggl(\frac{r-\delta}{1+\delta}\biggr)^{n}\sum\limits_{k=n+1}^{\infty}
|f_{k}||1+\delta_{n}|^{k}\le
\sum\limits_{k=n+1}^{\infty}|f_{k}||1+\delta_{n}|^{k}
\biggl(\frac{r-\delta}{1+\delta}\biggr)^{k}$$
$$=\sum\limits_{k=n+1}^{\infty}|f_{k}|
\biggl(\frac{|1+\delta_{n}|}{1+\delta}\biggr)^{k}(r-\delta)^{k}
\le \sum\limits_{k=n+1}^{\infty}|f_{k}|(r-\delta)^{k}=o(1)$$
because the series $\sum\limits_{k=1}^{\infty}|f_{k}|(r-\delta)^{k}$ is
convergent for each $\delta\in (0,r).$  This means that
$$|f(1+\delta_{n})|=o\Biggl(\biggl(\frac{r-\delta}{1+\delta}\biggr)^{-n}\Biggr).\eqno(A.1)$$

On the other hand, we can consider the Taylor expansion of $f(z)$ at $z=1.$
As $z=1$ is a zero of order $p$ of $f(z),$ we have $f(z)=
\sum\limits_{k=p}^{\infty}g_{k}(z-1)^{k}$ with $g_{p}\neq 0.$
Hence,
$$|f(1+\delta_{n})|=\bigl(|g_{p}|+o(1)\bigr)|\delta_{n}|^{p},\eqno(A.2)$$
where $|g_{p}|>0.$ Thus, equalities $(A.1)$ and $(A.2)$ taken together
imply that
$$|\delta_{n}|=o\Biggl(\biggl(\frac{r-\delta}{1+\delta}\biggr)^{-n/p}\Biggr).$$
The proposition is proved.

\smallskip

Assume now that $\sum\limits_{k=0}^{\infty}|f_{k}|<\infty,$ but not
necessarily, $\sum\limits_{k=0}^{\infty}k|f_{k}|<\infty,$  and consider
the remaining case $f=\sum\limits_{k=0}^{\infty}f_{k}\neq 0.$
Let $\Delta_{n}$ be the distance
of $z=1$ from the set of zeros of $f_{n}(z).$
\footnote[7]{Strange as it may seem, only the case of $f\neq 0$ is mainly considered in [3].
As the author of this paper pointed out in [4] (see page 667), if $f=0,$ then
the behavior of $\Delta_{n}$ depends also on the rate of approach of $f(z)$
to $f(1)$ and hence, is more difficult to characterize.}
If $r>1,$ then
$\Delta_{n}$ is bounded away from zero.
The classical result of R. Jentzsch that every point of the boundary of
the circle of convergence
is a limit point of zeros of partial sums (see [10]) implies that if $r=1,$ then
$\liminf\limits_{n\to\infty}\Delta_{n}=0.$ However, the following proposition shows that
convergence of $\Delta_{n}$ to $0$ cannot be fast.

\smallskip

{\bf Proposition A.3}.
{\sl Assume that $\sum\limits_{k=0}^{\infty}|f_{k}|<\infty$
and $f=\sum\limits_{k=0}^{\infty}f_{k}\neq 0.$
Then $\lim\limits_{n\to\infty}n\Delta_{n}=\infty.$}

\smallskip

{\bf Proof:}
Let $1+\delta_{n}$ be a zero of $f_{n}(z)$ closest to $z=1$ (so, $\Delta_{n}=|\delta_{n}|$)
and $1+\delta_{n}^{*}$ be a point of the
interval $[1,1+\delta_{n}]$ at which the maximum of $|f_{n}^{\prime}(z)|$ on $[1,1+\delta_{n}]$
is attained (note that $|\delta_{n}^{*}|\le |\delta_{n}|$). Then
for sufficiently large $n,$ we have
$$\frac{|f|}{2}\le
|\sum\limits_{k=0}^{n}f_{k}|=|f_{n}(1+\delta_{n})-f_{n}(1)|=
\bigl|\int\limits_{1}^{1+\delta_{n}}f_{n}^{\prime}(z)dz\bigr|$$
$$\le \max\limits_{z\in [1,1+\delta_{n}]}|f_{n}^{\prime}(z)||\delta_{n}|\le
|\delta_{n}|\sum\limits_{k=0}^{n}k|f_{k}||(1+\delta_{n}^{*})^{k-1}|$$
$$\le |\delta_{n}|\sum\limits_{k=0}^{n}k|f_{k}|(1+|\delta_{n}^{*}|)^{k-1}
\le
|\delta_{n}|\sum\limits_{k=0}^{n}k|f_{k}|(1+|\delta_{n}|)^{k}$$
$$\le
|\delta_{n}|(1+|\delta_{n}|)^{n}\sum\limits_{k=0}^{n}k|f_{k}|
\le
|\delta_{n}|e^{n|\delta_{n}|}\sum\limits_{k=0}^{n}k|f_{k}|.$$
So,
$$\frac{n|f|}{2\sum\limits_{k=0}^{n}k|f_{k}|}
<n\Delta_{n}e^{n\Delta_{n}}\le e^{2n\Delta_{n}}.$$
As it was shown in the proof of Proposition 1, if $\sum\limits_{k=0}^{\infty}|f_{k}|<\infty,$ then
$\sum\limits_{k=1}^{n}k|f_{k}|=o(n).$
This means that if $f\neq 0,$ then
the LHS of the above inequality tends to $\infty$ as $n\to\infty.$
The same must also hold for the RHS and hence, for $n\Delta_{n}$ itself.
The proposition is proved.

\bigskip

\centerline{\bf Appendix A.2. Almost triangular non-negative matrices}

\smallskip

A matrix is almost triangular if
all its entries above some superdiagonal (or below some subdiagonal)
equal zero. So, at least half its entries can be positive. However,
the following proposition shows that under a natural condition
on its entries, it has finite instrinsic spectral radius and hence,
one can also say about its recurrent properties (note that one cannot
do this, for instance, in the case of the all ones infinite matrix).

\smallskip

{\bf Proposition A.4}. {\sl Let $M$ be an almost triangular non-negative
matrix. If its entries are uniformly bounded from above, then
$\lambda(M)<\infty.$}

{\bf Proof:} Let $k\ge 1$ and $M_{k}$ be the two-sided infinite matrix
all of whose entries above the $k$th superdiagonal are zeros and
all of whose entries on this superdiagonal and below it are equal to one.
Then $M_{k}$ is the adjacency matrix
of the Cayley digraph on $\Bbb{Z}$ with the difference set
$S_{k}=-\Bbb{N}\bigcup \{0,...,k\}.$
According to [25], $\lambda(M_{k})=f(\theta_{k}),$ where
$f(\theta)$ is defined on $(1,\infty)$ by
$$f(\theta)=\sum\limits_{s\in S_{k}}\theta^{s}=
\sum\limits_{s=1}^{\infty}\theta^{-s}+\sum\limits_{s=0}^{k}
\theta^{s}=\frac{\theta^{-1}}{1-\theta^{-1}}+\frac{\theta^{k+1}-1}{\theta-1}=
\frac{\theta^{k+1}}{\theta-1}$$
and $\theta_{k}$ is a unique positive solution to
$$\frac{\partial f(\theta)}{\partial \theta}=
\frac{(k+1)\theta^{k}(\theta-1)-\theta^{k+1}}{(\theta-1)^{2}}=
\frac{k\theta^{k+1}-(k+1)\theta^{k}}{(\theta-1)^{2}}=0.$$
One can see that $\theta_{k}=1+\frac{1}{k}$ and hence,
$\lambda(M_{k})=k\Bigl(1+\frac{1}{k}\Bigr)^{k+1}.$ So, if
all entries above the $k$th superdiagonal of $M$ are zeros and
all non-zero entries of $M$ are not greater than $m,$ then
$$\lambda(M)\le m\lambda(M_{k})\le
mk\Bigl(1+\frac{1}{k}\Bigr)^{k+1}\le m(k+1)e.$$
The proposition is proved.

\bigskip

\centerline{\bf References }

\smallskip

[1] M. Beckmann, C.B. McGuire, and C. Winsten,
{\sl Studies in the Economics of Transportation.}
Yale University Press, New Haven, Connecticut, 1956.

\smallskip

[2] M. Derevyagin, L. Perotti, and M. Wojtylak,
Truncations of a class of pseudo-Hermitian tridiagonal matrices,
J. Math. Anal. Appl. 438:2 (2016), 738-758.

\smallskip

[3] A. Dvoretzky,
On the theorem of Jentzsch,
Proc. Nat. Acad. Sci. USA 35:5 (1949), 246-252.

\smallskip

[4] A. Dvoretzky,
On sections of power series,
Ann. Math. 51:3 (1950), 643-696.

\smallskip

[5] P. Erdos, W. Feller, H. Pollard,
A property of power series with positive coefficients,
Bull. Amer. Math. Soc. 55:2 (1949), 201-204.

\smallskip

[6] L. Golinskii,
Spectra of infinite graphs with tails,
Linear and Multilinear Algebra 64 (2016), 2270-2296;
arXiv:1503.04952v1 [math.CO].

\smallskip

[7] F. Gosselin, J.-D. Lebreton,
Asymptotic properties of infinite Leslie matrices,
J. Theor. Biol. 256:2 (2009), 157-163.

\smallskip

[8] A.C. Hansen,
On the approximation of spectra of linear operators on Hilbert spaces,
J. Funct. Anal. 254:8 (2008), 2092-2126.

\smallskip

[9] P. de la Harpe,
Spectral multiplicity functions of adjacency operators and
cospectral infinite graphs,
Algebra and Discrete Math. 37 (2024), 44-84; arXiv:2308.
04339v2 [math.CO].

\smallskip

[10] R. Jentzsch,
Untersuchungen zur Theorie der Folgen analytischer Funktionen,
Acta Math. 41:1 (1916), 219-251.

\smallskip

[11] S. Matveenko $\&$ S. Ouvry,
Area distribution of two-dimensional random walks and non-Hermitian
Hofstadter quantum mechanics, J. Phys. A 47 (2014), 185001;
arXiv:1309.4611v1 [cond-mat. stat-mech].

\smallskip

[12] B. Mohar, W. Woess,
A survey on spectra of infinite graphs,
Bull. London Math. Soc. 21:3 (1989), 209-234.

\smallskip

[13] S.P. Novikov,
The Schrodinger operator on graphs and topology,
Russian Math. Surveys 52:6 (1997), 1320-1321.

\smallskip

[14] R. Nussbaum,
The radius of the essential spectrum,
Duke Math. J. 37:3 (1970), 473-478.

\smallskip

[15] N.N. Popov,
On the rate of convergence of countable Markov chains,
Theory Probab. and Appl. 24:2 (1980), 401-405.

\smallskip

[16] W.E. Pruitt, Eigenvalues of non-negative matrices,
Ann. Math. Statist.  35 (1964), 1797-1800.

\smallskip

[17] T.A. Sarymsakov, {\sl Elements of the theory of Markov processes } [in Russian],
G.I.T.T.L., Moscow, 1954.

\smallskip

[18] S.V. Savchenko, On the spectra of finite submatrices of infinite irreducible
matrices, Russian Math. Surveys 52:3 (1997), 619-620.

\smallskip

[19] S.V. Savchenko, On (sub)stochastic and transient weightings of infinite strong digraphs,
arXiv:2311.13340 [math.CO].

\smallskip

[20] E. Seneta, Finite approximations to infinite non-negative matrices,
Math. Proc. Camb. Phil. Soc. 63:4 (1967), 983-992.

\smallskip

[21] E. Seneta, {\sl Non-negative matrices and Markov chains}, Springer, Berlin, 1981.

\smallskip

[22] J. Swart, Necessary and sufficient conditions for a non-negative matrix
to be strongly $R$-positive, arXiv:1709.09459 [math.PR].

\smallskip

[23] G. Szego, Uber die Nullstellen von Polynomen, die in einem Kreis gleichmabig
konvergieren, Sitzungsber. Berlin Math. Ges.  21 (1922), 59-64.

\smallskip

[24] D. Vere-Jones, Ergodic properties of nonnegative matrices-I,
Pacific J. of Math.  22:2 (1967), 361-386.

\smallskip

[25] W. Woess, {\sl Random Walks on Infinite Graphs and Groups},
Cambridge University Press, 2000.

\end{document}